\documentclass[11pt,a4paper]{article}
\usepackage[margin=1in]{geometry}

\usepackage{amsmath,amssymb,amsthm}
\usepackage{enumitem}
\usepackage{tikz}

\usepackage[hidelinks,bookmarksnumbered]{hyperref}
\hypersetup{pdftitle={Forbidden subgraphs for bounded H-avoiding chromatic numbers},
  pdfauthor={Boram Park and Yoshio Sano}}

\theoremstyle{plain}
\newtheorem{theorem}{Theorem}[section]
\newtheorem{lemma}[theorem]{Lemma}
\newtheorem{claim}[theorem]{Claim}
\newtheorem{proposition}[theorem]{Proposition}
\newtheorem{corollary}[theorem]{Corollary}
\newtheorem{fact}[theorem]{Fact}

\theoremstyle{definition}
\newtheorem{problem}[theorem]{Problem}

\newcommand{\ch}{\mathrm{ch}}
\newcommand{\st}{\mathrm{st}}

\title{Forbidden subgraphs for bounded $H$-avoiding chromatic numbers}

\author{Boram Park\thanks{
Department of Mathematics Education, 
Seoul National University, 
Seoul, Republic of Korea.
E-mail: \texttt{borampark@snu.ac.kr}}
\and 
Yoshio Sano\thanks{
Department of Computer Science, 
Institute of Systems and Information Engineering, 
University of Tsukuba, 
Tsukuba, Ibaraki, Japan.
E-mail: \texttt{sano@cs.tsukuba.ac.jp}}}

\date{}

\begin{document}

\maketitle

\begin{abstract}
For a graph $H$ with at least two edges, an $H$-avoiding coloring of a graph $G$ is a proper coloring of $G$ with no bicolored copy of $H$.
We characterize the graphs $F$ for which the $H$-avoiding chromatic number is bounded on the class of graphs containing no $F$ as a subgraph, and show that the same characterization holds for its list version.
This characterization answers four questions of Choi, Kim, and Park (2019).
For each such graph $F$ on $f\ge2$ vertices, the list $H$-avoiding chromatic number of every $F$-free graph is at most $(f-1)^2$, and the leading coefficient is best possible in general.
\end{abstract}



\section{Introduction and Main Results}\label{sec:intro}

All graphs are finite and simple, and have at least one vertex.
For a vertex $v$ of a graph $G$, let $N_G(v)$ denote its neighborhood and $\deg_G(v)$ denote its degree.
A \textit{$k^+$-vertex} means a vertex with degree at least $k$.
For a vertex $v$ of a digraph $D$, let $N^+_D(v)$ and $N_D^-(v)$ denote its sets of out-neighbors and in-neighbors, respectively.
Let $\Delta^+(D)$ denote the maximum out-degree of $D$.
For a graph $F$, a graph $G$ is \textit{$F$-free} if $G$ contains no subgraph isomorphic to $F$.
A graph (coloring) parameter $p$ is \textit{bounded} on a class $\mathcal C$ of graphs if there is a constant $c$ such that $p(G)\le c$ for every graph $G\in\mathcal C$.

A \textit{proper coloring} of a graph $G$ assigns distinct colors to adjacent vertices.
The \textit{chromatic number} $\chi(G)$ of $G$ is the minimum number of colors in a proper coloring of $G$.
A \textit{list assignment} $L$ for $G$ assigns a set $L(v)$ of available colors to each vertex $v$ of $G$.
The \textit{list chromatic number} $\ch(G)$ of $G$ is the least nonnegative integer $k$ 
such that every list assignment $L$ with $|L(v)|\ge k$ for every vertex $v$ 
admits a proper coloring $\varphi$ with $\varphi(v)\in L(v)$ for every vertex $v$ of $G$.

In a proper coloring of $G$, a subgraph of $G$ is \textit{bicolored} if its vertices receive at most two colors.
A \textit{bicolored component} is a component of the subgraph of $G$ induced by the union of two distinct color classes.
A proper coloring is a \textit{star coloring} if it has no bicolored $P_4$ and an \textit{acyclic coloring} if it has no bicolored cycle.
Star and acyclic colorings go back to Gr\"unbaum~\cite{Gru73}.
We write $\chi_{\st}(G)$ and $\chi_{\mathrm a}(G)$ for the star and acyclic chromatic numbers of $G$, respectively, and $\ch_{\st}(G)$ and $\ch_{\mathrm a}(G)$ for their list versions.
See also~\cite{ACKKR04,FRR04}.

Gr\"unbaum~\cite{Gru73} suggested studying proper colorings in which the subgraph induced by any two color classes has a prescribed property.
Aravind and Subramanian~\cite{AS11} studied proper colorings with forbidden connected subgraphs in unions of a fixed number of color classes. 
Along these lines, Choi, Kim, and Park~\cite{CKP19} introduced $H$-avoiding 
colorings for connected graphs $H$. 
For a graph $H$ with at least two edges, an \textit{$H$-avoiding coloring} of a graph $G$ is a proper coloring of $G$ with no bicolored copy of $H$.
The \textit{$H$-avoiding chromatic number} $\chi_H(G)$ of $G$ is the minimum number of colors in such a coloring.
The \textit{list $H$-avoiding chromatic number} $\ch_H(G)$ is the least nonnegative integer $k$ such that every list assignment $L$ with $|L(v)|\ge k$ for every vertex $v$ admits an $H$-avoiding coloring $\varphi$ with $\varphi(v)\in L(v)$ for every vertex $v$ of $G$.
By definition, $\chi(G)\le\chi_H(G)\le\ch_H(G)$.
If a graph $H_1$ with at least two edges is a subgraph of a graph $H_2$, then every $H_1$-avoiding coloring is an $H_2$-avoiding coloring.
Hence $\chi_{H_2}(G)\le\chi_{H_1}(G)$ and $\ch_{H_2}(G)\le\ch_{H_1}(G)$ for every graph $G$.
The \textit{square} $G^2$ of a graph $G$ has vertex set $V(G)$, with two vertices adjacent if their distance in $G$ is one or two.
A $P_3$-avoiding coloring of $G$ is precisely a proper coloring of $G^2$, so $\chi_{P_3}(G)=\chi(G^2)$ and $\ch_{P_3}(G)=\ch(G^2)$.
For $H=P_4$, we have $\chi_{P_4}(G)=\chi_\st(G)$ and $\ch_{P_4}(G)=\ch_\st(G)$.
Every bicolored subgraph of a properly colored graph is bipartite, so $\chi_H(G)=\chi(G)$ and $\ch_H(G)=\ch(G)$ for a graph $G$ and a nonbipartite graph $H$.

Let $H$ be a fixed connected bipartite graph with $m\ge2$ edges.
Aravind and Subramanian~\cite{AS13} proved that 
$\chi_H(G)=O(\Delta^{m/(m-1)})$ 
for every graph $G$ of maximum degree $\Delta\ge1$.
K{\i}rt{\i}\c{s}o\u{g}lu and \"Ozkahya~\cite{KO24} gave an explicit bound of this order when $H$ is a path on at least four vertices.
Recently Lu, Ying, and Song~\cite{LYS26} proved that for a fixed forest $F$, every $F$-free graph $G$ of sufficiently large maximum degree $\Delta$ 
satisfies
\[
\chi_H(G)=O\!\left(\frac{\Delta^{m/(m-1)}}{(\log \Delta)^{1/(m-1)}}\right). 
\]
Throughout the paper, for a bipartite graph $H$ with at least one edge, we let 
\[ 
s(H) = \min 
\left\{ 
\max_{x\in X}\deg_H(x) 
\,\Bigm|\, 
(X,V(H)\setminus X)\text{ is a bipartition of } H 
\right\}, 
\]
where a bipartition is a partition of $V(H)$ into two independent sets.
For an integer $s\ge1$, let $\mathcal{F}_s$ be the class of forests in which any two $(s+1)^+$-vertices in the same component are at even distance.
Choi, Kim, and Park~\cite{CKP19} proved the following when $H$ is a connected bipartite graph.

\begin{theorem}[{\cite{CKP19}}]\label{thm:CKP}
Let $H$ be a connected bipartite graph with at least two edges, and let $F$ be a graph.
\begin{itemize}[nosep]
\item[\textup{(i)}] 
Suppose that $H$ is a star and $F$ has no isolated vertices.
Then $\chi_H$ is bounded on the class of $F$-free graphs if and only if $F$ is a star.
\item[\textup{(ii)}] 
Suppose that $H$ is a nonstar with $s(H)=2$.
Then $\chi_H$ is bounded on the class of $F$-free graphs if and only if $F\in \mathcal{F}_2$.
\end{itemize}
\end{theorem}

They asked for the corresponding characterizations for arbitrary connected bipartite graphs $H$, both for $\chi_H$ and for $\ch_H$.
They also asked separately about $\chi_{K_{3,3}}$ and about $\ch_\st$ for the forests in \textup{(ii)}.
We answer their questions at the end (see Section~\ref{sec:concl}).

Our main theorem extends Theorem~\ref{thm:CKP} to all graphs $H$ with at least two edges and all graphs $F$ with at least two vertices, and to list coloring, giving a complete structural characterization of the pairs $(H,F)$ for which $\chi_H$ and $\ch_H$ are bounded on the class of $F$-free graphs.
Here $2K_2$ denotes a matching of size two.

\begin{theorem}\label{thm:main}
Let $H$ be a graph with at least two edges, and let $F$ be a graph with at least two vertices.
The following statements are equivalent.
\begin{itemize}[nosep]
\item[\textup{(i)}] $\chi_H$ is bounded on the class of $F$-free graphs.
\item[\textup{(ii)}] $\ch_H$ is bounded on the class of $F$-free graphs.
\item[\textup{(iii)}] The graphs $H$ and $F$ satisfy one of the following conditions:
  \begin{itemize}[nosep]
  \item[\textup{(a)}] $H$ is nonbipartite and $F$ is a forest.
  \item[\textup{(b)}] $\Delta(H)=|E(H)|$ and $\Delta(F)=|E(F)|$.
  \item[\textup{(c)}] $H$ is a bipartite graph containing both $P_3$ and $2K_2$ as subgraphs, and $F\in\mathcal{F}_{s(H)}$.
  \item[\textup{(d)}] Both $H$ and $F$ have maximum degree at most one.
  \end{itemize}
\end{itemize}
\end{theorem}

It is easy to see that the graphs $F$ in Theorem~\ref{thm:main}\textup{(iii)} are forests  
(see Lemma~\ref{lem:Ramsey}).
From Theorem~\ref{thm:main}, we see that for every bipartite graph $H$ with $s=s(H)\ge3$, there are infinitely many classes of $F$-free graphs with unbounded star chromatic number and bounded list $H$-avoiding chromatic number.
For each integer $s\ge3$, we obtain such examples by considering forests $F\in\mathcal{F}_s\setminus\mathcal{F}_2$ and taking $H=K_{s,s}$.

For the case $s(H)\ge2$, we use the following generalization of star coloring.
For an integer $s\ge2$, an \textit{$s$-star coloring} of a graph $G$ is a proper coloring such that each bicolored component $C$ has a color class whose vertices all have degree at most $s-1$ in $C$. 
When $s=2$, then it is a star coloring. 
We write $\chi_{\st,s}(G)$ for the minimum number of colors in an $s$-star coloring of $G$ and $\ch_{\st,s}(G)$ for the corresponding list version.
It is easy to observe that for a bipartite graph $H$ with at least two edges, every $s$-star coloring is $H$-avoiding whenever $2 \le s \le s(H)$. 

We next bound $\ch_H(G)$ for an $F$-free graph $G$ in terms of the order of $F$.

\begin{theorem}\label{thm:upper}
Let $H$ be a graph with at least two edges, let $F$ be a graph on $f\ge2$ vertices, and let $G$ be an $F$-free graph.
Suppose that $H$ and $F$ satisfy condition~\textup{(iii)} of Theorem~\ref{thm:main}.
\begin{itemize}[nosep]
\item[\textup{(i)}] 
For a nonbipartite graph $H$, we have $\ch_H(G)=\ch(G)\le f-1$.
\item[\textup{(ii)}] 
For a bipartite graph $H$ with $s(H)=1$, we have $\ch_H(G)\le(f-2)^2+1$.
\item[\textup{(iii)}] 
For a bipartite graph $H$ with $s(H)\ge2$,
for every integer $s$ with $2 \le s \le s(H)$ and $F\in\mathcal{F}_s$, we have 
\[ 
\ch_H(G)\le\ch_{\st,s}(G)\le\min\left\{(f-1)^2,\left(\frac12+\frac1{s-1}\right)f^2\right\}. 
\]
\end{itemize}
In all three cases, $\ch_H(G)\le(f-1)^2$.
\end{theorem}

The uniform bound in Theorem~\ref{thm:upper} has the best possible leading coefficient, as shown by taking $H=P_3$ and $F=K_{1,r+2}$ for each prime power $r$.
More precisely, the point--line incidence graph $G$ of the projective plane $\mathrm{PG}(2,r)$ is $(r+1)$-regular and hence $K_{1,r+2}$-free.
Since the $r^2+r+1$ point vertices form a clique in $G^2$, we have $\ch_{P_3}(G)\ge\chi_{P_3}(G)\ge r^2+r+1=f^2-5f+7$, where $f=|V(F)|=r+3$.

Taking $H=P_4$ and $s=2$ in Theorem~\ref{thm:upper}\textup{(iii)} and using the fact that $\ch_{\mathrm a}(G)\le\ch_\st(G)$ for every graph $G$, we obtain the following corollary. 
It improves a bound obtainable by combining the arguments of Dvo\v{r}\'ak~\cite{Dvo08} and Dvo\v{r}\'ak--Esperet~\cite{DE14} to the quadratic bound.

\begin{corollary}\label{cor:star}
For a forest $F\in\mathcal{F}_2$ on $f\ge2$ vertices, every $F$-free graph $G$ satisfies $\ch_{\mathrm a}(G)\le\ch_\st(G)\le(f-1)^2$.
\end{corollary}
 
This paper is organized as follows.
Section~\ref{sec:prelim} gives the preliminaries.
Section~\ref{sec:main} proves Theorem~\ref{thm:upper} and then Theorem~\ref{thm:main}, using the coloring bounds proved in Section~\ref{sec:upper}.
Section~\ref{sec:concl} gives remarks, including the answers to the four problems of Choi, Kim, and Park~\cite{CKP19}.

\section{Preliminaries}\label{sec:prelim}

The following collects some results from the literature for use in our proofs.

\begin{fact}\label{fact:prior-results}
\leavevmode
\begin{itemize}
\item[\textup{(i)}] \textup{(Erd\H{o}s--S\'os theorem~\cite{AB26,RS26,Wood26})} 
Let $T$ be a tree on $t\ge2$ vertices.
Every graph of average degree greater than $t-2$ contains $T$. 
\item[\textup{(ii)}] \textup{(Erd\H{o}s~\cite{Erd59})} 
For all positive integers $g$ and $k$, there is a graph $G$ of girth greater than $g$ with $\chi(G)>k$.
\end{itemize}
\end{fact}

The following are elementary observations.

\begin{fact}\label{fact:forests}
Let $F$ be a forest on $f\ge 2$ vertices.
\begin{itemize}
\item[\textup{(i)}] 
For every integer $s\ge1$, 
$F\in \mathcal{F}_s$ 
if and only if it admits a bipartition $(X,V(F)\setminus X)$ such that $1 \le \deg_F(x) \le s$ for every $x \in X$.
\item[\textup{(ii)}] 
Every graph of minimum degree at least $f-1$ contains $F$.
Consequently, every $F$-free graph is $(f-2)$-degenerate.
\item[\textup{(iii)}] 
Let $H$ be a graph containing $2K_2$. 
For every graph $G$ and every $X \subsetneq V(G)$, we have 
$\ch_H(G) \le |X| + \ch_H(G-X)$.
\end{itemize}
\end{fact}

Fact~\ref{fact:forests}\textup{(iii)} follows by assigning pairwise distinct colors from their lists to the vertices of $X$ and removing these colors from the lists on $G-X$, and then every bicolored subgraph meeting $X$ has a vertex incident to all its edges, so it cannot contain $H$.

We collect basic observations needed for our proofs. 
The case $s=2$ of the following is due to Albertson et al.~\cite{ACKKR04}.

\begin{lemma}\label{fact:in}
Let $s\ge2$ be an integer and let $\varphi$ be a proper coloring of a graph $G$.
Then $\varphi$ is an $s$-star coloring if and only if $G$ has an orientation $D$ such that $\varphi(u)\ne\varphi(w)$ for every directed path $uvw$ in $D$ and each vertex has at most $s-1$ out-neighbors of any one color.
\end{lemma}

\begin{proof}
Suppose first that $\varphi$ is an $s$-star coloring.
For each bicolored nontrivial component $C$, choose a color class $A_C$ such that $\deg_C(v)\le s-1$ for every $v\in A_C$, and orient every edge of $C$ from $A_C$ to the other class. 
We call this orientation $D$.
No bicolored component contains a directed path of length two, so $\varphi(u)\ne\varphi(w)$ for every directed path $uvw$ in $D$.
Fix a vertex $v$ of $G$ and a color $\alpha$ appearing on an out-neighbor of $v$. Let $C$ be the bicolored component containing $v$ with colors
$\varphi(v)$ and $\alpha$. Then $v\in A_C$, so $v$ has $\deg_C(v)\le s-1$ out-neighbors of color $\alpha$.

Conversely, suppose that $D$ is an orientation with the stated properties, and let $C$ be a bicolored component with an edge.
{In the orientation $D$, if a vertex $v$ of $C$ had both an in-neighbor $u$ and an out-neighbor $w$ in $C$, then $uvw$ would be a directed path with $\varphi(u)=\varphi(w)$, a contradiction.}
Thus, each vertex has only in-neighbors or only out-neighbors in $C$.
These two types alternate along every path in $C$, so by connectedness the vertices with outgoing edges in $C$ form one of its color classes.
For every vertex $v$ in this class, all its neighbors in $C$ are out-neighbors of the same color, so $\deg_C(v)=|N_D^+(v)\cap V(C)|\le s-1$.
Hence $\varphi$ is an $s$-star coloring.
\end{proof}

\begin{lemma}\label{prop:forest-density}
Let $F$ be a forest on $f\ge2$ vertices, and let $G$ be an $F$-free graph.
Let $q=\lceil(f-2)/2\rceil$.
Then $|E(G[X])|\le (f-2)|X|/2$ for every nonempty $X\subseteq V(G)$, and $G$ has an orientation with maximum out-degree at most $q$.
\end{lemma}

\begin{proof}
Let $T$ be a tree on $f$ vertices obtained by joining the components of $F$.
Then the graph $G[X]$ is $T$-free for every nonempty $X\subseteq V(G)$.
By Fact~\ref{fact:prior-results}\textup{(i)}, its average degree $2|E(G[X])|/|X|$ is at most $f-2$, which gives the first assertion.

If $q=0$, then $f=2$ and so $E(G)=\emptyset$, so we assume $q \ge 1$. 
Construct a bipartite graph $B$ whose left part is $E(G)$ and whose right part consists of $q$ copies $v_1,\ldots,v_q$ of each vertex $v$ of $G$.
For each edge $e=uv$ of $G$, join the vertex $e$ of $B$ to all $q$ copies of $u$ and all $q$ copies of $v$.

For a nonempty set $A\subseteq E(G)$, let $X$ be the set of endpoints of the edges in $A$.
The neighborhood $N_B(A)$ consists of all $q$ copies of each vertex in $X$.
Since $A\subseteq E(G[X])$, the first assertion gives 
\[ 
|A|\le |E(G[X])|\le \frac{f-2}{2}|X|\le q|X|=|N_B(A)|. 
\]
By Hall's theorem, $B$ has a matching that covers $E(G)$.
If an edge $e=uv$ is matched to a copy of $u$ in $B$, orient $e$ from $u$ to $v$ in $G$.
At most $q$ edges are directed away from each vertex of $G$, since the matching uses each of its $q$ copies at most once.
\end{proof}

For graphs $G_1$ and $G_2$, their union $G_1\cup G_2$ is the graph with vertex set $V(G_1)\cup V(G_2)$ and edge set $E(G_1)\cup E(G_2)$. 
 %우리가 뒤에서는 꼭짓점의 집합이 같은 G, J에 대해 렘마 4.1은 쓰고 있어요. 큰 문제는 없을 것 같은데, 기호를 정의하지 않으면 오히려 늘 디스조인트 유니언이라고 생각할까봐서요. 이건 서론으로 가도 됩니다.

\begin{lemma}\label{lem:component-reduction}
Let $F$ be a graph on $f\ge2$ vertices, and let $G$ be an $F$-free graph with at least $f$ vertices.
Then there are a component $C$ of $F$ on $t\ge2$ vertices and a set $X\subseteq V(G)$ such that $|X|\le f-t$ and $G-X$ is $C$-free.
\end{lemma}

\begin{proof}
Let $F_1,\ldots,F_m$ be the components of $F$, listed in any order, and let $t_i=|V(F_i)|$ for $1\le i\le m$, so that $t_1+\cdots+t_m=f$.
Let $j$ be the largest integer with $0\le j\le m$ such that $G$ contains pairwise vertex-disjoint subgraphs $F_1',\ldots,F_j'$ with $F_i'\cong F_i$ for $1\le i\le j$.
Such a $j$ exists, since the condition holds trivially for $j=0$.
If $j=m$, then $F_1'\cup\cdots\cup F_m'$ is a copy of $F$ in $G$, which is impossible since $G$ is $F$-free.
Hence $j\le m-1$.

Fix such subgraphs $F_1',\ldots,F_j'$, and let $X=V(F_1')\cup\cdots\cup V(F_j')$, $C=F_{j+1}$, and $t=t_{j+1}$.
Since $t_1+\cdots+t_{j+1}\le f$, we have $|X|=t_1+\cdots+t_j\le f-t$.
If $G-X$ contained a copy of $C$, then this copy together with $F_1',\ldots,F_j'$ would give pairwise vertex-disjoint copies of $F_1,\ldots,F_{j+1}$ in $G$, contradicting the choice of $j$.
Hence $G-X$ is $C$-free.

It remains to show that $t\ge2$.
Since $|V(G)|\ge f$, we have $|V(G-X)|\ge f-|X|\ge t\ge1$.
Thus $G-X$ has a vertex, and so it contains a copy of $K_1$.
Since $G-X$ is $C$-free, $C$ is not $K_1$, and hence $t\ge2$.
\end{proof}

\section{Proofs of the main results}\label{sec:main}

The following lemma extends an argument in \cite{CKP19}.

\begin{lemma}\label{lem:Ramsey}
Let $H$ be a graph with at least two edges and let $F$ be a graph.
Suppose that $\chi_H$ is bounded on the class of $F$-free graphs. 
Then $F$ is a forest.
In addition, if $H$ is bipartite, then $F\in\mathcal{F}_{s(H)}$.
\end{lemma}

\begin{proof}
Choose an integer $k_0\ge2$ such that $\chi_H(G)\le k_0$ for every $F$-free graph $G$. By Fact~\ref{fact:prior-results}\textup{(ii)}, there is a graph $G_0$ of girth greater than $|V(F)|$ with $\chi(G_0)>k_0$.
Since $\chi_H(G_0)\ge\chi(G_0)>k_0$, $G_0$ contains $F$.
A cycle of $F$ would have length at most $|V(F)|$, so $F$ is a forest.

Suppose that $H$ is bipartite and let $s=s(H)$.
Suppose for a contradiction that $F\notin\mathcal{F}_s$.
Then some component of $F$ contains two vertices $u,v$ of degree at least $s+1$ at odd distance.
We choose a bipartition $(X,Y)$ of $H$ such that $\max_{y\in Y}\deg_H(y)=s$, so $|X|\ge s$.
Let $N$ be a sufficiently large integer depending on $k_0$, $s$, and $|X|$, and let $P$ be an independent set of $k_0N$ vertices.
For each $s$-subset $S$ of $P$, add $k_0|Y|$ vertices with neighborhood $S$, and let $B$ be the resulting graph.

The graph $B$ is $F$-free. Indeed, in any copy of $F$ in $B$, the images of $u$ and $v$ would both lie in $P$, since every vertex of $B$ outside $P$ has degree $s$.
The path from $u$ to $v$ in $F$ would then give a path of odd length in $B$ with both endpoints in $P$, which is impossible.

Consider an $H$-avoiding coloring
$\varphi$ of $B$ with at most $k_0$ colors.
By the pigeonhole principle, 
at least $N$ vertices of $P$ have the same vertex color $\alpha$ under $\varphi$, and we let $P_0$ be the set of vertices in $P$ with color $\alpha$ under $\varphi$.
We define a function $\psi$ that assigns to each $s$-subset $S$ of $P_0$ a color used on at least $|Y|$ of the vertices added for $S$. 
By Ramsey's theorem, $P_0$ contains a set $U$ of size $|X|$ 
such that $\psi(S)=\beta$ for every $s$-subset $S$ of $U$ 
(note that $\alpha\neq \beta$). 
Thus, for every $s$-subset $S$ of $U$, there are at least $|Y|$ vertices $z$ with $\varphi(z)=\beta$ and $N_B(z)=S$.

We map $X$ bijectively to $U$.
Since $\deg_H(y)\le s\le |U|$ for every $y\in Y$, extend the image of each $N_H(y)$ to an $s$-subset $S_y$ of $U$.
For each $y\in Y$ in turn, choose a vertex of color $\beta$ added for $S_y$ as its image.
There are at least $|Y|$ candidates, each adjacent to the images of all neighbors of $y$.
Even if $S_y$ has occurred before, at most $|Y|-1$ of these candidates have been used.  The images of $X$ and $Y$ have colors $\alpha$ and $\beta$, respectively, so the resulting copy of $H$ is bicolored, a contradiction.
\end{proof}

The bounds of the following propositions will be proved in Section~\ref{sec:upper}.

%\begin{samepage}
\begin{proposition}\label{prop:finite-bound}
Let $s\ge2$ be an integer, let $F\in\mathcal{F}_s$ be a forest on $f\ge2$ vertices, and let $G$ be an $F$-free graph.
If $f\le3$, then $\ch_{\st,s}(G)\le f-1$.
For $f\ge4$, let $q=\lceil(f-2)/2\rceil$.
Then 
\[ 
\ch_{\st,s}(G)\le\begin{cases} 2q^2+(f-2)\left(1+2\left\lfloor\dfrac{q-1}{s-1}\right\rfloor\right), &s\le q,\\[6pt] 2q^2+f-1,&s>q. \end{cases} 
\]
\end{proposition}
%\end{samepage}

\begin{proposition}\label{prop:star-quadratic}
Let $s\ge2$ be an integer, let $F\in\mathcal{F}_s$ be a forest on $f\ge2$ vertices, and let $G$ be an $F$-free graph.
Then $\ch_{\st,s}(G)\le(f-1)^2$.
\end{proposition}

Using the above bounds, we prove Theorem~\ref{thm:upper} first. 

\begin{proof}[Proof of Theorem~\ref{thm:upper}]
In \textup{(i)}, $\ch_H(G)=\ch(G)$, so Fact~\ref{fact:forests}\textup{(ii)} gives the bound $f-1$.

We will prove \textup{(ii)}. 
Let $H$ be a bipartite graph with $s(H)=1$. 
Suppose first that $H$ and $F$ satisfy Theorem~\ref{thm:main}\textup{(iii)(b)}.
Since $\Delta(H)=|E(H)|\ge2$ and $\Delta(F)=|E(F)|$, $H$ contains $P_3$ and $F$ is a subgraph of $K_{1,f-1}$, so $\ch_H(G)\le\ch(G^2)\le\Delta(G)^2+1\le(f-2)^2+1$.

In cases~(c) or (d) of Theorem~\ref{thm:main}\textup{(iii)}, every component of $F$ with an edge is a star {and $H$ contains $2K_2$ as a subgraph}.
If $|V(G)|<f$, then  $\ch_H(G)\le |V(G)|\le f-1\le(f-2)^2+1$.
Assume $|V(G)|\ge f$.
By Lemma~\ref{lem:component-reduction}, choose a component $C$ of $F$ on $t\ge2$ vertices and a set $X\subseteq V(G)$ such that $|X|\le f-t$ and $G-X$ is $C$-free.
Since $C=K_{1,t-1}$, we have $\Delta(G-X)\le t-2$.
In~\textup{(c)}, $H$ contains $P_3$, so $\ch_H(G-X)\le\ch((G-X)^2)\le(t-2)^2+1$.
In~\textup{(d)}, $C=K_2$, so $G-X$ is edgeless and the same bound holds.
By Fact~\ref{fact:forests}\textup{(iii)}, 
$\ch_H(G) \le |X|+ \ch_H(G-X) \le f-t+(t-2)^2+1 \le (f-2)^2+1$. 

For \textup{(iii)}, let $s$ be an integer with $2\le s\le s(H)$ and $F\in\mathcal{F}_s$.
Every $s$-star coloring is $H$-avoiding, so Proposition~\ref{prop:star-quadratic} gives $\ch_H(G)\le\ch_{\st,s}(G)\le(f-1)^2$.
For $f\le3$, Proposition~\ref{prop:finite-bound} gives $\ch_{\st,s}(G)\le f-1\le f^2/2$.
For $f\ge4$, let 
$q = \lceil (f-2)/2 \rceil$. 
Then $q\le(f-1)/2$ and $2(q-1)\le f-3$, 
so both cases of Proposition~\ref{prop:finite-bound} give 
\[ 
\ch_{\st,s}(G) \le \frac{f^2-1}{2} + \frac{(f-2)(f-3)}{s-1} 
\le \left( \frac{1}{2} + \frac{1}{s-1} \right)f^2. 
\]
\end{proof}

Now, we prove Theorem~\ref{thm:main}.

\begin{proof}[Proof of Theorem~\ref{thm:main}]
Since $\chi_H(G)\le\ch_H(G)$ for every graph $G$, \textup{(ii)} implies \textup{(i)}. 
If \textup{(iii)} holds, then 
Theorem~\ref{thm:upper} gives $\ch_H(G)\le(f-1)^2$ for every $F$-free graph $G$, 
where $f=|V(F)|$, and so \textup{(ii)} holds.
It remains to show that \textup{(i)} implies \textup{(iii)}.

Suppose that \textup{(i)} holds, and choose an integer $k\ge2$ such that $\chi_H(G)\le k$ for every $F$-free graph $G$.
By Lemma~\ref{lem:Ramsey}, $F$ is a forest, and $F\in\mathcal{F}_{s(H)}$ if $H$ is bipartite.
This gives \textup{(a)} when $H$ is nonbipartite, so suppose that $H$ is bipartite.

Suppose that some vertex $z$ of $H$ is incident to every edge.
In any proper coloring of a sufficiently large star $G$ with at most $k$ colors, at least $|V(H)|-1$ leaves have the same color.
Mapping $z$ to the center and the other vertices of $H$ to distinct such leaves gives a bicolored copy of $H$.
By the choice of $k$, this star $G$ contains $F$.
Hence some vertex of $F$ is incident to every edge of $F$, which gives \textup{(b)}.
If $\Delta(H)\le1$, then in any proper coloring of a sufficiently large matching $M$ with at most $k$ colors, some $|V(H)|$ edges receive the same pair of colors.
Map the edges of $H$ to distinct edges of this collection and its isolated vertices to unused endpoints of the remaining edges.
This gives a bicolored copy of $H$, so the matching $M$ contains $F$ by the choice of $k$.
Hence $\Delta(F)\le1$, which gives \textup{(d)}.
In the remaining case, $H$ contains $P_3$, and it also contains $2K_2$ 
since pairwise intersecting edges of a bipartite graph have a common endpoint.

Together with $F\in\mathcal{F}_{s(H)}$, 
which is already established by Lemma~\ref{lem:Ramsey}, 
this gives \textup{(c)}. 
Therefore, \textup{(iii)} holds. 
\end{proof}

\begin{corollary}\label{cor:sstar}
Let $s\ge2$ be an integer and let $F$ be a graph on $f\ge 2$ vertices.
The class of $F$-free graphs has bounded $\chi_{\st,s}$ if and only if it has bounded $\ch_{\st,s}$, and this holds if and only if $F\in\mathcal{F}_s$.
\end{corollary}

\begin{proof}
If $F\in\mathcal{F}_s$, then Proposition~\ref{prop:star-quadratic} bounds $\ch_{\st,s}$ and hence $\chi_{\st,s}$ on the class of $F$-free graphs.

Conversely, every $s$-star coloring is $K_{s,s}$-avoiding, so boundedness of $\chi_{\st,s}$ implies boundedness of $\chi_{K_{s,s}}$ on the same class.
Since $s(K_{s,s})=s$, Lemma~\ref{lem:Ramsey} gives $F\in\mathcal{F}_s$.
\end{proof}

\section{Proofs of the coloring bounds}\label{sec:upper}

In this section, we prove Propositions~\ref{prop:finite-bound} and~\ref{prop:star-quadratic}.

\subsection{Proof of Proposition~\ref{prop:finite-bound}}

\begin{lemma}\label{lem:cover}
Let $s\ge2$ and $d\ge1$ be integers, and let $F\in\mathcal{F}_s$ be a forest on $f\ge2$ vertices.
Let $D$ be an orientation of an $F$-free graph $G$ with $\Delta^+(D)\le d$.
There is a graph $J$ on $V(G)$ satisfying both of the following.
%\begin{enumerate}[label=\textup{(\alph*)},leftmargin=2.2em]
\begin{enumerate}[label=\textup{(\alph*)}]
\item 
$J$ has an acyclic orientation of maximum out-degree at most 
$k=(f-2)\left\lfloor \frac{d-1}{s-1} \right\rfloor$.
Hence $|E(J[X])|\le k(|X|-1)$ for every nonempty $X\subseteq V(G)$.
\item 
For every $w\in V(G)$, the set $N_D^+(w)$ is 
the union of at most $s-1$ pairwise disjoint subsets of $V(G)$, 
each of which induces a clique in $G\cup J$.
\end{enumerate}
\end{lemma}

\begin{proof}
If $d<s$, the edgeless graph $J$ on $V(G)$ suffices, since each out-neighborhood is the union of at most $s-1$ singleton cliques.
Assume $d \ge s$. 

\begin{claim}\label{claim1}
For every nonempty set $R\subseteq V(G)$, 
there exist a vertex $v\in R$ and a set $U\subseteq V(G)\setminus\{v\}$ 
with $|U|\le f-2$ 
such that, in the digraph $D-U$, 
every in-neighbor of $v$ has at most $s-1$ out-neighbors in $R\setminus U$, including $v$ itself.
\end{claim}

\begin{proof}[Proof of Claim~\ref{claim1}]
Fix a nonempty set $R\subseteq V(G)$.
If $|R|\le f-1$, choose any $v\in R$ and let $U=R\setminus\{v\}$.
Then $|U|\le f-2$ and $R\setminus U=\{v\}$, so the claim holds since $s\ge2$.
Assume that $|R|\ge f$.
By Fact~\ref{fact:forests}\textup{(i)}, choose a bipartition $(A,B)$ of $F$ such that $1\le\deg_F(b)\le s$ for every $b\in B$.

Suppose 
that no such pair $(v,U)$ exists.
We will reach a contradiction by constructing 
an injective graph homomorphism 
$\phi\colon V(F)\to V(G)$ that maps $A$ into $R$. 
For each component $C$ of $F$, 
choose a root $r_C\in A\cap V(C)$.
Since $|R|\ge f$, we can assign distinct images $\phi(r_C)\in R$ to all the roots.
Order the vertices of $B$ as $b_1,\ldots,b_{|B|}$ in nondecreasing order of their distance from the root of their component.

Suppose that, for some $1 \le i \le |B|$, 
$\phi$ has been defined {injectively} on all roots $r_C$ and, 
for each $j<i$, on $b_j$ and all its children {so that $\phi(a)\in R$ for every vertex $a\in A$ whose image has already been assigned under $\phi$}. 
We extend $\phi$ to $b_i$ and its children as follows. 
Let $x$ be the parent of $b_i$ and let $y_1,\ldots,y_t$ be {the children} of $b_i$.
The image $v=\phi(x)$ is already defined and belongs to $R$, since $x$ is a root or a child of some $b_j$ with $j<i$.
Let $U$ consist of all images assigned so far except $v$.
Since $b_i$ has not yet been assigned an image, $|U| \le f-2$.

By our assumption that no desired pair $(v,U)$ exists, we can choose an in-neighbor $w$ of $v$ in $D-U$ with at least $s$ out-neighbors in $R\setminus U$.
Since $w \notin U\cup\{v\}$, it has not yet been chosen as an image under $\phi$.
One of these out-neighbors is $v$, so at least $s-1$ others lie in $R\setminus(U\cup\{v\})$.
Choose $t=\deg_F(b_i)-1\le s-1$ distinct such out-neighbors $z_1,\ldots,z_t$.
These vertices are distinct from $w$ and all previously assigned images.
Let $\phi(b_i) = w$ and $\phi(y_h) = z_{{h}}$ for $1 \le h \le t$.
This extends $\phi$ injectively, maps the children of $b_i$ into $R$, and sends every edge incident to $b_i$ to an edge of $G$.

After repeating these $|B|$ steps, $\phi$ is defined on all of $V(F)$ {and $\phi$ maps $A$ to $R$}.
Every edge of $F$ is incident to a vertex of $B$, so $\phi$ preserves all edges of $F$.
Thus $G$ contains a subgraph isomorphic to $F$, a contradiction.
\end{proof}

Let $r=\lfloor(d-1)/(s-1)\rfloor$.
Then $r\ge1$ and $k=(f-2)r$.
We prove by induction on $|R|$ the following assertion:
\begin{quote}
For every nonempty set $R\subseteq V(G)$, 
there is a graph $J_R$ on $R$ with an acyclic orientation of maximum out-degree at most $k$ 
such that, for every $w\in V(G)$, the set $N_D^+(w)\cap R$ is 
the union of at most $s-1$ pairwise disjoint sets, 
each of which is a clique in $G[R]\cup J_R$.
\end{quote}
Since taking $R=V(G)$ gives the desired graph $J$, it is sufficient to prove the assertion.
The assertion is immediate when $|R|=1$. 
Assume that $|R|\ge 2$, and choose $v$ and $U$ as in Claim~\ref{claim1}.
Let $R'=R\setminus\{v\}$ and take  {a graph} $J_{R'}$ by the induction hypothesis.
For each $w\in V(G)$, the induction hypothesis gives a partition of $N_D^+(w)\cap R'$ into $s-1$ classes that are cliques in $G[R']\cup J_{R'}$, where we allow empty classes.

We construct a graph $J_R$ on $R$ by extending $J_{R'}$ as follows (see Figure~\ref{fig:lem:winU:wnotinU}). 
First, add {the vertex $v$ and} edges $vu$ for each $u\in U\cap R'$ with $vu\notin E(G)$.
For each $w\in N_D^-(v)$, we proceed as follows.
If $w\notin U$, {then} Claim~\ref{claim1} gives at most $s-2$ vertices of $N_D^+(w)\cap R'$ outside $U$, and therefore, some class $C$ lies entirely in $U$, and {we insert $v$ into $C$} without adding extra edges.
If $w\in U$, {then we} choose a smallest class {$C$ (note that $|C|\le \lfloor\frac{d-1}{s-1} \rfloor = r$),  and then add} the missing edges from $v$ to $C$ and insert $v$ {into $C$}.
Let $J_R$ be the {resulting} graph.
For $w\in N_D^-(v)$, inserting $v$ into the chosen class gives the required partition of $N_D^+(w)\cap R$ into cliques of $G[R]\cup J_R$.
For $w\notin N_D^-(v)$, we have $N_D^+(w)\cap R=N_D^+(w)\cap R'$, 
so the original partition remains valid.

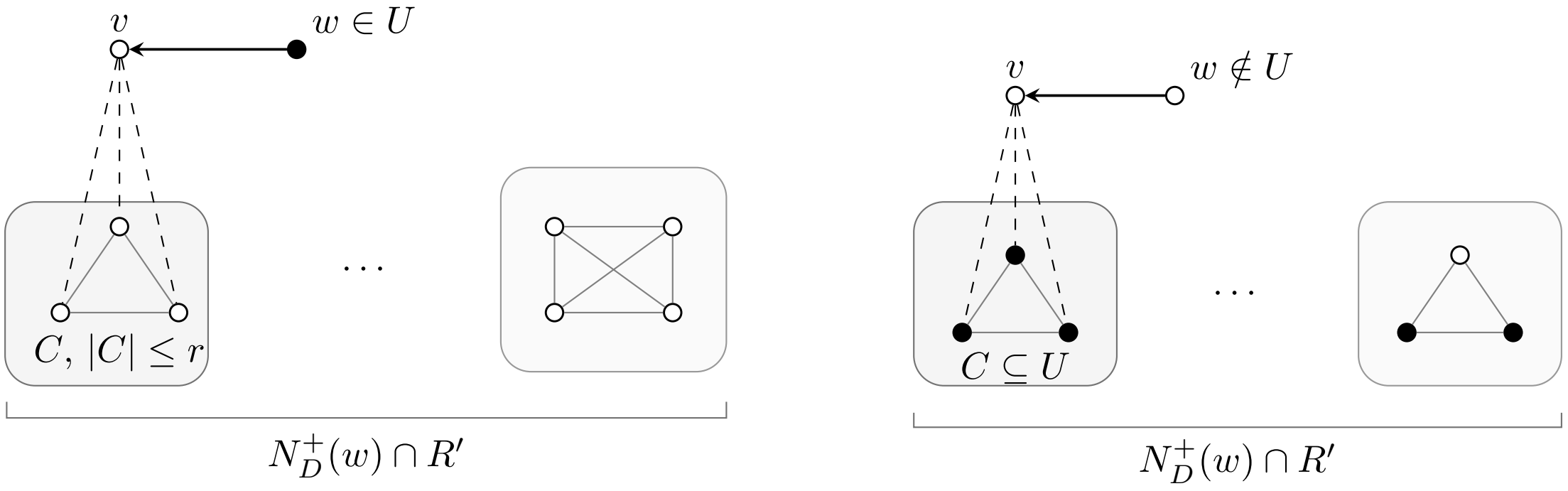
\begin{figure}[htbp]
\centering
\begin{tikzpicture}[
    x=1cm,y=1cm,
    font=\small,
    vertex/.style={circle,draw=black,fill=white,minimum size=4.6pt,inner sep=0pt,line width=.55pt},
    inU/.style={vertex,fill=black},
    present/.style={line width=.65pt},
    added/.style={->,>=stealth,densely dashed,line width=.75pt},
    every label/.style={font=\small,inner sep=2pt}]

\begin{scope}
\draw[scale=0.9, fill=black!4,draw=black!55,rounded corners=8pt] (.15,1.30) rectangle (2.25,3.20);
\draw[fill=black!2,draw=black!40,rounded corners=8pt] (4.75,1.30) rectangle (6.85,3.20);
  \node at (1.20,1.48) {$C$, $|C|\le r$};
  \node at (3.50,2.25) {$\cdots$};
  \node[vertex,label=above:$v$] (bv) at (1.20,4.30) {};
  \node[inU,label=above right:{$w\in U$}] (bw) at (2.85,4.3) {};
  \node[vertex] (b1) at (.65,1.85) {};
  \node[vertex] (b2) at (1.75,1.85) {};
  \node[vertex] (b3) at (1.20,2.65) {};
  \node[vertex] (b4) at (5.25,1.85) {};
  \node[vertex] (b5) at (6.35,1.85) {};
  \node[vertex] (b6) at (5.25,2.65) {};
  \node[vertex] (b7) at (6.35,2.65) {};
  \draw[black!50] (b1)--(b2)--(b3)--(b1)--cycle;
  \draw[black!50] (b4)--(b5)--(b7)--(b6)--(b4)--cycle (b4)--(b7) (b5)--(b6);
  \draw[->,>=stealth,line width=.7pt] (bw)-- (bv);
  \draw[dashed]   (bv)--(b1) (bv)--(b2) (bv)--(b3);
  \draw[black!55] (.15,1.02)--(.15,.87)--(6.85,.87)--(6.85,1.02);
  \node at (3.50,.52) {$N_D^+(w)\cap R'$};
\end{scope}

\begin{scope}[scale=0.9, xshift=9.40cm]
  \draw[fill=black!4,draw=black!55,rounded corners=8pt] (.15,1.30) rectangle (2.25,3.20);
  \draw[fill=black!2,draw=black!40,rounded corners=8pt] (4.75,1.30) rectangle (6.85,3.20);
  \node at (1.20,1.48) {$C\subseteq U$};
  \node at (3.50,2.25) {$\cdots$};
  \node[vertex,label=above:$v$] (av) at (1.20,4.30) {};
  \node[vertex,label=above right:{$w\notin U$}] (aw) at (2.85,4.3) {};
  \node[inU] (a1) at (.65,1.85) {};
  \node[inU] (a2) at (1.75,1.85) {};
  \node[inU] (a3) at (1.20,2.65) {};
  \node[inU] (a4) at (5.25,1.85) {};
  \node[inU] (a5) at (6.35,1.85) {};
  \node[vertex] (a6) at (5.80,2.65) {};
  \draw[black!50] (a1)--(a2)--(a3)--(a1)--cycle;
  \draw[black!50] (a4)--(a5)--(a6)--(a4)--cycle;
  \draw[->,>=stealth,line width=.7pt] (aw)-- (av);
  \draw[dashed] (av)--(a1) (av)--(a2) (av)--(a3);
  \draw[black!55] (.15,1.02)--(.15,.87)--(6.85,.87)--(6.85,1.02);
  \node at (3.50,.52) {$N_D^+(w)\cap R'$};
\end{scope}
\end{tikzpicture}
\caption{Inserting $v$ into a clique class when $w\in U$ (left) and $w\notin U$ (right).
Hollow vertices lie outside $U$, and filled vertices lie in $U$. 
Dashed lines indicate the edges joining $v$ to the chosen class $C$ in $G[R]\cup J_R$.}
\label{fig:lem:winU:wnotinU}
\end{figure}

Keep 
the acyclic orientation of $J_{R'}$ and direct every edge of $J_R$ incident to $v$ away from $v$. 
This gives an acyclic orientation of $J_R$, 
since $v$ has no incoming edges, 
and the out-degrees of the vertices in $R'$ are unchanged.
The initial additions contribute at most $|U\setminus N_D^-(v)|$ edges, 
since every in-neighbor of $v$ is already adjacent to $v$ in $G$.
Only the classes chosen for $w \in U \cap N_D^-(v)$ require additional edges, at most $r$ for each such $w$.
Thus, the out-degree of $v$ is at most
\[
|U \setminus N_D^-(v)| + r|U \cap N_D^-(v)| \le r|U| \le r(f-2)=k.
\]
This completes the induction.
\end{proof}

Now, we are ready to prove Proposition~\ref{prop:finite-bound}.

\begin{proof}[Proof of Proposition~\ref{prop:finite-bound}]
If $f=2$, then $G$ is edgeless and so $\ch_{\st,s}(G)\le 1$.
If $f=3$, then $F$ is a subgraph of $P_3$, 
so $G$ is a matching together with isolated vertices and therefore $\ch_{\st,s}(G)\le 2$.
Assume $f\ge4$.
By Lemma~\ref{prop:forest-density}, choose an orientation $D$ of $G$ with $\Delta^+(D)\le q$.
Let $G_2$ be the graph on $V(G)$ joining the ends of every directed path of length two in $D$. We apply Lemma~\ref{lem:cover} to $G$ and its orientation $D$ with $d=q$ to obtain $J$.
Let $Q$ be the graph obtained from $G$ by adding edges in $E(G_2)\cup E(J)$ and let $k=(f-2)\lfloor \frac{q-1}{s-1}\rfloor$.

For every nonempty $X\subseteq V(G)$, we have $|E(G_2[X])|\le q^2|X|$, since at most $q^2$ directed paths of length two in $D$ start at each vertex of $X$.
Together with Lemma~\ref{prop:forest-density} and Lemma~\ref{lem:cover}\textup{(a)}, this gives
\begin{align*}
2|E(Q[X])|
& \le 2|E(G[X])|+2|E(G_2[X])|+2|E(J[X])| \\
& \le (f-2)|X|+2q^2|X|+2k(|X|-1) \\
& = (f-2+2q^2+2k)|X|-2k.
\end{align*}
If $s\le q$, then $k>0$ and $Q[X]$ has average degree strictly less than $2q^2+f-2+2k$.
If $s>q$, then $k=0$ and $Q[X]$ has average degree at most $2q^2+f-2$.
In either case, given any list assignment $L$ with lists of the stated size, we can greedily obtain a proper $L$-coloring $\varphi$ of $Q$.
One  can check that $\varphi$ is an $s$-star coloring of $G$ by Lemma~\ref{fact:in}, since 
the edges of $G_2$ ensure that the ends of every directed path of length two in $D$ have distinct colors and  Lemma~\ref{lem:cover}\textup{(b)} implies that each out-neighborhood contains at most $s-1$ vertices of any one color.
\end{proof}

\subsection{Proof of Proposition~\ref{prop:star-quadratic}}

\begin{proof}[Proof of Proposition~\ref{prop:star-quadratic}]
We prove the bound by induction on $f$. 
For $f=2,3,4$, Proposition~\ref{prop:finite-bound} gives bounds of $1,2,5$, respectively, so assume $f\ge5$. 
If $F$ is a star, then $\Delta(G)\le f-2$, 
so $\ch_{\st,s}(G) \le \ch(G^2) \le (f-2)^2+1$ for every $s\ge2$. 
Assume that $F$ is not a star. 

Let $q=\lceil(f-2)/2\rceil$.
It suffices to prove $\ch_{\st,s}(G)\le f-1+4q^2-2q$. 
Suppose that $s \ge 3$.
If $s\le q$, 
then $1+2 \lfloor (q-1)/(s-1) \rfloor \le q$, 
so Proposition~\ref{prop:finite-bound} gives $\ch_{\st,s}(G) \le 2q^2+q(f-2) \le 4q^2$.
If $s>q$, then Proposition~\ref{prop:finite-bound} gives $\ch_{\st,s}(G)\le2q^2+f-1$. 
Both bounds are at most $f-1+4q^2-2q$. 
It remains to consider the case where $s=2$.
 
First, suppose that $F$ is disconnected.
If $|V(G)|<f$, distinct colors suffice. 
Otherwise, by Lemma~\ref{lem:component-reduction}, choose a component $C$ of $F$ on $t\ge2$ vertices and a set $X\subseteq V(G)$ such that $|X|\le f-t$ and $G-X$ is $C$-free.
Since $F$ is disconnected, $2 \le t \le f-1$.
Since $C$ is a tree in $\mathcal{F}_2$ and $t<f$, 
the induction hypothesis gives $\ch_\st(G-X)\le(t-1)^2$. 
Since $P_4$ contains $2K_2$ and $\ch_\st=\ch_{P_4}$, 
by Fact~\ref{fact:forests}\textup{(iii)}, 
we have 
$\ch_\st(G)\le |X|+\ch_\st(G-X)\le f-t+(t-1)^2=f-1+(t-1)(t-2)\le(f-2)^2+1$.

Now suppose that $F$ is connected. 
By Fact~\ref{fact:forests}\textup{(i)}, 
choose a bipartition $(A,B)$ of $F$ such that every vertex of $B$ has degree at most two.
Since $F$ is not a star, $|A|\ge2$. 
Counting the edges of $F$ at their endpoints in $B$ gives $|A|+|B|-1\le2|B|$, 
so $f \ge 2|A|-1$ and $|A|\le q+1$.

By Lemma~\ref{prop:forest-density}, 
there is 
an orientation $D$ of $G$ with $\Delta^+(D)\le q$. 
Let $Q$ be obtained from $G$ by joining the ends of every directed path of length two in $D$ and joining every pair of distinct out-neighbors of each vertex. 
By Lemma~\ref{fact:in}, 
every proper coloring of $Q$ is a star coloring of $G$.
Thus $\ch_\st(G)\le\ch(Q)$, and by greedy list coloring it suffices to show that every nonempty induced subgraph of $Q$ has average degree at most $f-2+4q^2-2q$. 

Fix a nonempty set $X\subseteq V(G)$, and let $Y=\{x\in X\mid\deg_G(x)\ge f-1\}$. 
Note that it is enough to show that $2|E(Q[X])| \le (f-2+4q^2-2q)|X|$.
Let $\mathcal P$ be the set of unordered pairs of distinct vertices in $Y$ with a common in-neighbor in $D$. 
For convenience, we write $(y,z)$ for the unordered pair $\{y,z\}$.

\begin{claim}\label{claim2}
$|\mathcal P| \le q(q-1)|Y|$.
\end{claim}

\begin{proof}[Proof of Claim~\ref{claim2}]
We may assume that $\mathcal P \ne \emptyset$.
Let $n=|V(G)|$.
Since $Y$ contains a vertex of degree at least $f-1$, we have $n\ge f\ge q+1$.
We assign each pair $(y,z)$ in $\mathcal P$ to one common in-neighbor of its endpoints, 
and call it $I(y,z)$.
Let $\mathcal P_1$ be the set of triples $(y,z;I(y,z))$ for $(y,z)\in\mathcal P$, 
where $(y,z;w)$ and $(z,y;w)$ denote the same element.
Then $|\mathcal P_1|=|\mathcal P|$.

For each function $\ell \colon V(G) \to \{1,\ldots,q\}$  
and each $w$ with $\ell(w) \ne 1$, 
choose one triple $(y,z;w)\in\mathcal P_1$ 
satisfying $\ell(y)=\ell(z)=1$, if such a triple exists. 
Let $\mathcal P_2(\ell)$ be the set of triples chosen for $\ell$.
Define a graph $L_\ell$ by
\[
V(L_\ell) = \{ y \in Y \mid \ell(y)=1 \}, \qquad
E(L_\ell) = \{ yz \mid (y,z;w) \in\mathcal P_2(\ell) \}.
\]
Then $|E(L_\ell)|=|\mathcal P_2(\ell)|$.
Let $T$ be the tree on $A$ obtained from $F$ by deleting its leaves in $B$ and suppressing the remaining vertices of $B$.
Suppose that $L_\ell$ contains a copy $T'$ of $T$.
For each edge $yz$ of $T'$, 
let $w$ be the unique vertex with $(y,z;w)\in\mathcal P_2(\ell)$ 
and replace $yz$ by the path $ywz$ in $G$.
The internal vertices of these paths are distinct, 
since no two triples in $\mathcal P_2(\ell)$ have the same third coordinate.
They lie outside $V(T')$, 
since their labels differ from $1$ whereas every vertex of $T'$ has label $1$. 
We could then restore the deleted leaves one at a time, since each parent has its image in $Y$ and at most $f-2$ of its neighbors have been used while a leaf is still missing.
This would give a copy of $F$ in $G$.
Thus, for every such function $\ell$, 
$L_\ell$ is $T$-free. 
By Lemma~\ref{prop:forest-density},
$|E(L_\ell)|
\le \frac{|A|-2}{2}|V(L_\ell)|
\le \frac{q-1}{2}|V(L_\ell)|$,
where the inequality also holds when $V(L_\ell)=\emptyset$. 
Hence, together with fact that each vertex of $Y$ belongs to $V(L_\ell)$ for exactly $q^{n-1}$ functions $\ell$,
%\begin{eqnarray}\label{eq:upper}
%&& 
\begin{equation}\label{eq:upper}
\sum_\ell |E(L_\ell)| 
\le \frac{q-1}{2} \sum_\ell |V(L_\ell)| 
= \frac{q-1}{2}q^{n-1}|Y|.
\end{equation}
%\end{eqnarray} 
%수식위치이동했어요.}

For each $w\in V(G)$, 
take a set $S_w$ so that 
$(N_D^+(w) \cap Y)\subseteq S_w \subseteq V(G) \setminus \{w\}$ and $|S_w|=q$.
For $2\le j\le q$, 
let 
\[ 
\mathcal S_j = \{ (w,S) \mid S \subseteq S_w , |S|=j, \text{ and }(y,z;w)\in \mathcal{P}_1\text{ for some }y,z\in S \}.
\]
Double counting these incidences gives
\[
|\mathcal S_j|
\ge
\frac{\binom{q-2}{j-2}}{\binom j2}|\mathcal P|
=
\frac{\binom qj}{\binom q2}|\mathcal P|.
\]
For each $(w,S)\in\mathcal S_j$, exactly $(q-1)^{q-j+1}q^{n-q-1}$ functions $\ell$ satisfy $\ell(w)\ne1$ and $S_w\cap\ell^{-1}(1)=S$.
For each of these functions, 
$\mathcal P_2(\ell)$ contains exactly one triple with third coordinate $w$.
Conversely, every triple $(y,z;w)\in\mathcal P_2(\ell)$ is counted in this way exactly once, with $S = S_w \cap \ell^{-1}(1)$.
Using $|E(L_\ell)|=|\mathcal P_2(\ell)|$, counting these triples gives 
\[
%\begin{aligned}
\sum_\ell |E(L_\ell)|
%&
=
q^{n-q-1}
\sum_{j=2}^{q}(q-1)^{q-j+1}|\mathcal S_j| \ge
\frac{(q-1)q^{n-q-1}}{\binom q2}
\sum_{j=2}^{q}\binom qj(q-1)^{q-j}
\,|\mathcal P| \ge \frac{q^{n-2}}2|\mathcal P|,
%\end{aligned}
\]
where the last inequality follows from
\[
\sum_{j=2}^{q}\binom qj(q-1)^{q-j}
=
q^q-(2q-1)(q-1)^{q-1}
\ge \frac{q^q}{4}.
\]
By~\eqref{eq:upper},
\[
%\begin{aligned}
\frac{q^{n-2}}2|\mathcal P|
%& 
\le \sum_\ell |E(L_\ell)| 
\le \frac{q-1}{2}q^{n-1}|Y|.
%\end{aligned}
\]
Therefore $|\mathcal P|\le q(q-1)|Y|$. 
\end{proof}

We recall the graph $Q$, and to bound $|E(Q[X])|$, let $\mathcal{E}=E(Q[X])\setminus E(G[X])$. 
For each $x\in X\setminus Y$, let  $\mathcal{E}_x$ be the set of edges $xz\in\mathcal{E}$ such that either there is a directed path of length two from $x$ to $z$ in $D$ or $x$ and $z$ have a common in-neighbor in $D$.
Let $\mathcal{E}_Y$ be the set of edges in $\mathcal{E}$ that join the ends of a directed path of length two in $D$ starting in $Y$.
Then
\[
\mathcal {E}\subseteq
\left(\bigcup_{x\in X\setminus Y}\mathcal{E}_x\right)
\cup\mathcal{E}_Y\cup\mathcal{P}.
\]
For each $x\in X\setminus Y$, at most $q|N_D^+(x)|$ directed paths of length two start at $x$, since each out-neighbor of $x$ has at most $q$ out-neighbors.
Each $w\in N_D^-(x)$ has at most $q-1$ other out-neighbors, so $x$ belongs to at most $(q-1)|N_D^-(x)|$ pairs in $X$ with a common in-neighbor. 
Since $x\not\in Y$, we have $\deg_G(x)\le f-2$.  
Thus, it holds that 
\[
\begin{aligned}
 {|\mathcal{E}_x|\le}  \sum_{w \in N_D^+(x)} |N_D^+(w) \cap X|
+ \sum_{w \in N_D^-(x)} |N_D^+(w) \cap (X\setminus\{x\})| \ 
& \le q|N_D^+(x)|+(q-1)|N_D^-(x)| \\
& = (q-1)\deg_G(x)+|N_D^+(x)| \\
& \le (q-1)(f-2)+q \\
& \le 2q^2-q.
\end{aligned}
\]
Each vertex of $Y$ starts at most $q^2$ directed paths of length two, and Claim~\ref{claim2} gives 
\[   
|\mathcal{E}_Y|+|\mathcal{P}|\le\sum_{y\in Y}\sum_{z\in N_D^+(y)}
|N_D^+(z)\cap X|+|\mathcal P| \le q^2|Y|+|\mathcal P|
\le \bigl(q^2+q(q-1)\bigr)|Y|
=(2q^2-q)|Y|.
\]
Combining these bounds with Lemma~\ref{prop:forest-density}, we obtain 
\[
2|E(Q[X])|
\le 2|E(G[X])| + 2(2q^2-q)|X\setminus Y| + 2(2q^2-q)|Y| 
\le (f-2)|X|+2(2q^2-q)|X|,
\]
and so $2|E(Q[X])| \le (f-2+4q^2-2q)|X|$,
as required.
\end{proof}

\section{Remarks}\label{sec:concl}

Recall that for fixed $s\ge2$, the bound on $\ch_{\st,s}(G)$ in Proposition~\ref{prop:finite-bound} has leading term ${(\tfrac12+\tfrac1{s-1})f^2}$.
When $s\ge4$ and $H$ is a bipartite graph with $\delta(H)\ge s$, the following proposition gives an upper bound on $\ch_H(G)$ with the smaller leading coefficient $\tfrac{2}{s-1}$.

\begin{proposition}\label{prop:mindeg}
Let $s\ge 2$ be an integer, let $F\in\mathcal{F}_s$ be a forest on $f\ge2$ vertices, and let $H$ be a bipartite graph with $\delta(H)\ge s$. 
Then every $F$-free graph $G$ satisfies 
\[ 
\ch_H(G) \le \frac{2}{s-1}f^2+f-1. 
\]
\end{proposition}

\begin{proof}
Let $G$ be an $F$-free graph, and let $d=f-2$.
For every integer $s\ge2$ such that $F\in\mathcal{F}_s$ and $\delta(H)\ge s$, we show that 
\[ 
\ch_H(G) \le
\begin{cases} 
d+1 & \text{ if } s>d, \\ 
d\bigl(1+2\lfloor(d-1)/(s-1)\rfloor\bigr) & \text{ if } s\le d. 
\end{cases} 
\]
In both cases, the right-hand side is at most $2f^2/(s-1)+f-1$.

By Fact~\ref{fact:forests}\textup{(ii)}, $G$ is $d$-degenerate.
If $s>d$, then $\delta(H)>d$, so $G$ is $H$-free and $\ch_H(G)=\ch(G)\le d+1$.

Suppose $s\le d$. 
There exists an acyclic orientation $D$ of $G$ such that $\Delta^+(D)\le d$.
Let $J$ be the graph given by Lemma~\ref{lem:cover} for this orientation $D$, 
with $k = d \lfloor \frac{d-1}{s-1} \rfloor$.
For every nonempty $X\subseteq V(G)$, the bound on $|E(J[X])|$ together with Lemma~\ref{prop:forest-density} gives 
\[ 
2|E((G\cup J)[X])| \le d|X|+2k(|X|-1)<(d+2k)|X|, 
\] 
and so $G\cup J$ is $(d+2k-1)$-degenerate.
Given lists of size $d+2k$, 
choose a proper coloring $\varphi$ of $G\cup J$ from these lists.

By Lemma~\ref{lem:cover}\textup{(b)}, the out-neighborhood of each vertex is covered by at most $s-1$ cliques of $G\cup J$.
Each such clique contains at most one vertex of any given color, so each vertex has at most $s-1$ out-neighbors of any one color.
Suppose that $G$ contains a bicolored copy $H'$ of $H$.
Since $D$ is acyclic, the digraph $D[V(H')]$ has a source $v$.
Every neighbor of $v$ in $H'$ is an out-neighbor of $v$ in $D$.
Since $H'$ is bicolored and $\varphi$ is proper, 
all neighbors of $v$ in $H'$ have the same color. 
There are at least $\delta(H) \ge s$ of them, a contradiction.
\end{proof}

The following four questions were posed in~\cite{CKP19}. 

\begin{problem}[\cite{CKP19}]\label{prob:CKP}
Let $F$ be any graph with at least two vertices.
In \textup{(i)} and \textup{(iii)}, 
let $H$ be a connected bipartite graph with at least two edges. 
\begin{itemize}[nosep]
\item[\textup{(i)}] 
For which graphs $F$ is $\chi_H$ bounded on the class of $F$-free graphs?
\item[\textup{(ii)}] 
For which graphs $F$ is $\chi_{K_{3,3}}$ bounded on the class of $F$-free graphs?
\item[\textup{(iii)}] 
For which graphs $F$ is $\ch_H$ bounded on the class of $F$-free graphs?
\item[\textup{(iv)}] 
If $F$ is a forest in which any two $3^+$-vertices in the same component are at even distance, is $\ch_\st$ bounded on the class of $F$-free graphs?
\end{itemize}
\end{problem}

We answer parts~\textup{(i)}--\textup{(iv)} of Problem~\ref{prob:CKP} as follows.

\begin{itemize}[nosep]
\item[\textup{(i)}] 
By Theorem~\ref{thm:main}, if $H$ is a star, then boundedness holds exactly when some vertex of $F$ is incident to every edge of $F$.
If $H$ is a nonstar, it holds exactly when $F\in\mathcal{F}_{s(H)}$.
\item[\textup{(ii)}] 
Since $s(K_{3,3})=3$, the answer to \textup{(i)} gives precisely the forests $F\in\mathcal{F}_3$, in which any two $4^+$-vertices in the same component are at even distance.
For such a forest $F$ on $f\ge2$ vertices, 
Theorem~\ref{thm:upper}\textup{(iii)} with $s=3$ 
gives $\ch_{K_{3,3}}(G)\le(f-1)^2$ for every $F$-free graph $G$.

\item[\textup{(iii)}] 
Theorem~\ref{thm:main} gives the same characterization as in \textup{(i)}.

\item[\textup{(iv)}] 
Yes.
For $f=|V(F)|\ge2$, Corollary~\ref{cor:star} gives $\ch_\st(G)\le(f-1)^2$ for every $F$-free graph $G$.  
\end{itemize}

\section*{Acknowledgments}

Boram Park was supported by the National Research Foundation of Korea (NRF) grant funded by the Korea government (MSIT) (No.~RS-2025-00523206) and by the New Faculty Startup Fund from Seoul National University.
Yoshio Sano was supported by JSPS KAKENHI Grant Number JP23K03194 and MEXT Supporting Pioneering Research through AI for 1,000 Discovery challenges Program (SPReAD) Japan Grant Number JPMXP1726292712.

\section*{Declaration of generative AI use}

Anthropic Claude was used to assist in preparing an initial draft. 
The authors subsequently revised the manuscript and take full responsibility for its final content.


\begin{thebibliography}{99}
\setlength{\itemsep}{0pt} 

\bibitem{AB26}
T.~Adamczewski and T.~F. Bloom,
\href{https://arxiv.org/abs/2609.25050v1}{FrontierMath Erd\H{o}s},
arXiv:2609.25050v1 (2026).

\bibitem{ACKKR04}
M.~O. Albertson, G.~G. Chappell, H.~A. Kierstead, A.~K\"undgen, and R.~Ramamurthi, 
\href{https://doi.org/10.37236/1779}{Coloring with no $2$-colored $P_4$'s}, 
\textit{Electronic Journal of Combinatorics} \textbf{11} (2004), no.~1, Research Paper 26.

\bibitem{AS11}
N.~R. Aravind and C.~R. Subramanian, 
\href{https://doi.org/10.1002/jgt.20501}{Bounds on vertex colorings with restrictions on the union of color classes}, 
\textit{Journal of Graph Theory} \textbf{66} (2011), no.~3, 213--234.

\bibitem{AS13}
N.~R. Aravind and C.~R. Subramanian, 
\href{https://doi.org/10.1016/j.ejc.2011.09.045}{Forbidden subgraph colorings and the oriented chromatic number}, 
\textit{European Journal of Combinatorics} \textbf{34} (2013), no.~3, 620--631.

\bibitem{CKP19}
I.~Choi, R.~Kim, and B.~Park, 
\href{https://doi.org/10.1016/j.disc.2018.10.012}{Characterization of forbidden subgraphs for bounded star chromatic number}, 
\textit{Discrete Mathematics} \textbf{342} (2019), no.~3, 635--642.

\bibitem{Dvo08}
Z.~Dvo\v{r}\'ak, 
\href{https://doi.org/10.1016/j.ejc.2007.05.008}{On forbidden subdivision characterizations of graph classes}, 
\textit{European Journal of Combinatorics} \textbf{29} (2008), no.~5, 1321--1332.

\bibitem{DE14}
Z.~Dvo\v{r}\'ak and L.~Esperet, 
\href{https://doi.org/10.1016/j.ejc.2013.09.002}{Distance-two coloring of sparse graphs}, 
\textit{European Journal of Combinatorics} \textbf{36} (2014), 406--415.

\bibitem{Erd59}
P.~Erd\H{o}s, 
\href{https://doi.org/10.4153/CJM-1959-003-9}{Graph theory and probability}, 
\textit{Canadian Journal of Mathematics} \textbf{11} (1959), 34--38.

\bibitem{FRR04}
G.~Fertin, A.~Raspaud, and B.~Reed, 
\href{https://doi.org/10.1002/jgt.20029}{Star coloring of graphs}, 
\textit{Journal of Graph Theory} \textbf{47} (2004), no.~3, 163--182.


\bibitem{Gru73}
B.~Gr\"unbaum, 
\href{https://doi.org/10.1007/BF02764716}{Acyclic colorings of planar graphs}, 
\textit{Israel Journal of Mathematics} \textbf{14} (1973), 390--408.

\bibitem{KO24}
A.~K{\i}rt{\i}\c{s}o\u{g}lu and L.~\"Ozkahya, \href{https://doi.org/10.1007/s00373-023-02739-4}{Coloring of graphs avoiding bicolored paths of a fixed length}, 
\textit{Graphs and Combinatorics} \textbf{40} (2024), Paper No.~11.

\bibitem{LYS26}
Z.~Lu, Q.~Ying, and H.~Song, 
\href{https://arxiv.org/abs/2609.39716v1}{$(2,\mathcal{F})$-avoiding coloring and B-coloring under bipartite exclusions}, 
arXiv:2609.39716v1 (2026).

\bibitem{RS26}
O.~Riordan and A.~Scott,
\href{https://arxiv.org/abs/2609.15893v3}{A short proof of the Erd\H{o}s--S\'os Conjecture},
arXiv:2609.15893v3 (2026).

\bibitem{Wood26}
D.~R. Wood, 
\href{https://arxiv.org/abs/2609.17877v1}{The Erd\H{o}s--S\'os theorem}, 
arXiv:2609.17877v1 (2026).

\end{thebibliography}
\end{document}